\documentclass[11pt,a4paper]{article}

\usepackage{epsf,epsfig,amsfonts,amsgen,amsmath,amstext,amsbsy,amsopn,amsthm}
\usepackage{amsmath,times,mathptmx}
\usepackage{amsfonts,amsthm,amssymb}
\usepackage{graphicx}
\usepackage{latexsym,bm}
\usepackage{indentfirst}
\usepackage{color}
\usepackage[colorlinks=true,anchorcolor=blue,filecolor=blue,linkcolor=blue,urlcolor=blue,citecolor=blue]{hyperref}
\usepackage{float}
\usepackage{tikz}
\usepackage{verbatim}
\usepackage{mathrsfs}
\usepackage{amsthm}
\newtheorem{problem}{Problem}[section]
\usepackage{amsthm}
\theoremstyle{definition}
\newtheorem{definition}{Definition}[section]
\usetikzlibrary{arrows.meta}
\usepackage{tikz}
\usetikzlibrary{patterns}

\evensidemargin=\oddsidemargin
\evensidemargin=\oddsidemargin\topmargin=-1.5cm

\newtheorem{theorem}{Theorem}[section]

\newtheorem{lemma}{Lemma}[section]

\newtheorem{claim}{Claim}[section]

\addtocounter{section}{0}
\newcommand{\eps}{\varepsilon}

\usepackage{indentfirst}

\begin{document}

\title{\bf \LARGE A spectral version of Simonovits' generalized color-critical theorem
\footnote{Supported by the National Natural Science Foundation of China (No. 12571369) and the Stability Support Program for Basic Research (No. WZJC202601003).}}

\author{
{\bf Yuhan Zhang},~~{\bf Mingqing Zhai}\thanks{Corresponding author: mqzhai@njust.edu.cn (M. Zhai).} \\[2mm]
\small  School of Mathematics and Statistics, Nanjing University of Science and
Technology, \\
\small Nanjing, Jiangsu 210094, China
}

\date{}
\maketitle

\begin{abstract}
Simonovits introduced the notion of a generalized color-critical graph and settled the corresponding extremal problem for the number of edges.
More precisely, he proved that if $\mathcal{H}$ is a 
$q$-color-critical graph family with $\chi(\mathcal{H})=r+1\ge 3$, then for sufficiently
large $n$, every $n$-vertex $\mathcal{H}$-free graph $G$ satisfies
$e(G)\le e(L_{n,r,q})$, with equality if and only if $G\cong L_{n,r,q}$, where $L_{n,r,q}$ denotes the join of $K_{q-1}$ and the $r$-partite Tur\'an graph $T_r(n-q+1)$.

In this paper, we establish an edge-spectral counterpart of Simonovits' theorem for generalized color-critical graph families.
For each positive integer $t$, let $G_{q,r,t}$ be the join of $K_{q-1}$
and the complete $r$-partite graph with $t$ vertices in each part,
and set $m_t=e(G_{q,r,t})$.
For a fixed
$q$-color-critical graph family $\mathcal{H}$ with $q\ge 2$ and $\chi(\mathcal{H})=r+1\ge 4$,
we prove that  every $\mathcal{H}$-free graph $G$ with $m$ edges satisfies
$\rho(G)\le \rho(G_{q,r,t})$ for sufficiently large $m$, where $t$
is determined by $m_{t-1}<m\le m_t$.
Equality holds if and only if $G\cong G_{q,r,t}$.
This extends a classical result of Nikiforov for $K_{r+1}$-free graphs and a strengthening of Li, Liu, and Zhang for graphs without a fixed color-critical subgraph.
The proof combines the edge-spectral stability theorem and the dense-core method, 
together with a novel application of weighted walk estimates tailored to this edge-spectral problem.
\end{abstract}

\begin{flushleft}

\end{flushleft}

\section{Introduction}

All graphs are finite, simple, and undirected.
Since deleting isolated vertices preserves both the
number of edges and the spectral radius, we assume that
$G$ has no isolated vertices whenever the number of edges is prescribed.
For a graph $G$, let $V(G)$ and $E(G)$ denote its vertex set and edge set,
and write $e(G)=|E(G)|$. 
Let $A(G)$ be the adjacency matrix of $G$. The spectral radius
$\rho(G)$ is the largest eigenvalue of $A(G)$.
A graph is said to be $H$-free if it does not contain a subgraph isomorphic to $H.$
A graph $G$ is said to be $\mathcal H$-free if $G$ is $H$-free for every $H\in\mathcal H$.
For a finite nonempty family $\mathcal H$ of graphs, write $\chi(\mathcal H):=\min_{H\in\mathcal H}\chi(H)$.
Let $T_r(n)$ be the complete $r$-partite graph on $n$ vertices whose part sizes differ
by at most one.
We adopt the notion of generalized color-critical graph families introduced by Fang et al. \cite{Fang}, 
which was inspired by Simonovits' \cite{Simonovits1974,Simonovits1999} work on color-critical graphs.

\begin{definition}\label{defi}
Let $q\ge 1$ be an integer, and let $\mathcal{H}$ be a finite graph family such that
$\chi(\mathcal H)=r+1\geq3$ and $|V(H)|\geq q-1$ for every $H\in \mathcal{H}$.
We say that the family $\mathcal{H}$ is \emph{$q$-color-critical} if both of the
following conditions hold.

(i) For every $H\in\mathcal{H}$ and every $S\subseteq V(H)$ with $|S|=q-1$, we have $\chi(H-S)\geq r+1$.

(ii) There exists a graph $H\in\mathcal H$ that admits an $(r+1)$-coloring such that 
the subgraph induced by the first two color classes consists of $q$ independent edges together with possibly some isolated vertices.

\end{definition}

If the $q$-color-critical family $\mathcal H$ consists of a single member $H$, 
we call $H$ a $q$-color-critical graph.
In particular, a graph $H$ with $\chi(H)\geq3$ is $1$-color-critical if and only if it has an edge whose deletion decreases its chromatic number.
For two vertex-disjoint graphs $G$ and $H$, let $G\vee H$ denote their join, obtained from $G\cup H$ by adding all edges between $V(G)$ and $V(H)$.
Let $K_0$ denote the graph with no vertices, and for each nonnegative
integer $k$ let $I_k=\overline{K_k}$ be the edgeless graph on $k$ vertices.
Many important graphs are $1$-color-critical, including
the complete graphs $K_{r+1}$, even wheels $W_{2k+2}=K_1\vee C_{2k+1}$, and generalized books $B_{r,k}=K_r\vee I_k$, where $r\ge2$ and $k\ge1$.
Write
$L_{n,r,q}=K_{q-1}\vee T_r(n-q+1)$.
In particular, $L_{n,r,1}=T_r(n)$.
We now state Simonovits' generalized color-critical theorem.

\begin{theorem}(\cite{Simonovits1974,Simonovits1999}).\label{thm3}
Let $\mathcal{H}$ be a $q$-color-critical graph family with $\chi(\mathcal{H})=r+1\ge 3$.
For all sufficiently large $n$, every $n$-vertex $\mathcal{H}$-free graph $G$
satisfies
$
e(G)\le e(L_{n,r,q}),
$
with equality if and only if $G\cong L_{n,r,q}$.
\end{theorem}

The following graphs are typical examples of generalized color-critical graphs: 
the disjoint union of $1$-color-critical graphs with the same chromatic number \cite{Simonovits1974}, 
the Petersen graph \cite{Simonovits1999},
the dodecahedron graph \cite{Simonovits1999},
the Kneser graph $K(t,2)$ for $t\geq6$ \cite{Ma2025}, 
and certain powers of cycles \cite{Duanlu,Fangzhao2024}.
Fang et al. proved the following spectral version of Simonovits' theorem.

\begin{theorem}(\cite{Fang}).\label{thm4}
Let $\mathcal{H}$ be a $q$-color-critical graph family with $\chi(\mathcal{H})=r+1\ge 3$.
For all sufficiently large $n$, every $n$-vertex $\mathcal{H}$-free graph $G$
satisfies
$
\rho(G)\le \rho(L_{n,r,q}),
$
with equality if and only if $G\cong L_{n,r,q}$.
\end{theorem}

As noted in \cite{Fang}, when the forbidden graph $H$ is a single $q$-color-critical graph with $\chi(H)=r+1\ge 3$, 
the conclusion of Theorem~\ref{thm4} also follows from Theorem \ref{thm3} together with a result of Zhang \cite{Zhangwenqian}.
Let $H$ be a fixed $q$-color-critical graph with
$\chi(H)=r+1\ge 3$. 
Let $h=|V(H)|$. Condition (ii) of Definition \ref{defi} implies that $h\geq 2q$.
Define $H^{*}=(qK_2\cup I_{h-2q})\vee T_{r-1}((r-1)h).$
It is clear that $H^*$ is $q$-color-critical, and the coloring condition on $H$ implies that $H\subseteq H^*$. 
Hence, every $H$-free graph is $H^*$-free.
Zhang \cite{Zhangwenqian} proved that, for all sufficiently large $n$, 
every $n$-vertex $H^*$-free graph $G$ satisfies $\rho(G)\le \rho(L_{n,r,q})$, with equality if and only if $G\cong L_{n,r,q}$.
Condition (i) of Definition \ref{defi} implies that $L_{n,r,q}$ is $H$-free. 
Hence, $L_{n,r,q}$ is the spectral extremal graph among all $n$-vertex $H$-free graphs.
We now turn to the Brualdi--Hoffman--Tur\'an problem.

\begin{problem}\label{prob}
\textup{(}Brualdi--Hoffman--Tur\'{a}n problem\textup{)}.
For a fixed graph $H$ and a positive integer $m$, what is  the maximum spectral radius among all $H$-free graphs with $m$ edges?
\end{problem}

The study of Problem \ref{prob} can be dated back to 1970. 
Nosal \cite{N70} proved that every triangle-free graph $G$ with $m$ edges satisfies $\rho(G)\leq\sqrt{m}$. 
For $H=K_{r+1}$, 
Theorem~\ref{thm2} establishes a sharp upper bound on the spectral radius and characterizes the graphs for which equality holds.

\begin{theorem}(\cite{Nikiforov2002,Nikiforov2006}).\label{thm2}
If $G$ is a $K_{r+1}$-free graph with $m$ edges, then $\rho^2(G)\leq (1-1/r)2m$. 
Equality holds if and only if $G$ is a complete bipartite graph when $r=2$, and $G$ is a regular complete $r$-partite graph when $r\ge 3$.
\end{theorem}

For $k\ge1$, the book $B_k=B_{2,k}$ is the graph consisting of $k$ triangles sharing a
common edge. The booksize of a graph $G$ is the maximum number of triangles of $G$ that share a common edge.
Nikiforov \cite{Nikiforov2021} proved that, for every fixed positive integer $k$ and every sufficiently large $m$, 
each $B_k$-free graph $G$ of size $m$ satisfies $\rho(G)\le\sqrt{m}$, with equality if and only if $G$ is a complete bipartite graph.
Li, Liu, and Zhang \cite{LLZColorCritical} proved that, 
for fixed $r\ge 3$, $k\ge 1$ and all sufficiently large $m$, every $B_{r,k}$-free graph $G$ of size $m$ satisfies $\rho^{2}(G)\le(1-1/r)2m$, 
with equality if and only if $G$ is a regular complete $r$-partite graph.
For other forbidden graphs $H$, the corresponding spectral extremal problems for graphs with a fixed number of edges have also been studied, including cycles \cite{LiuLiYu2026,LiZhaiShu2024,ZhaiLinShu2021}, fans \cite{LZZfan,YuLiPeng2025}, and friendship graphs \cite{ChenYuan2024,LiLuPeng2023}.

For any fixed graph $H$ with $\chi(H)=r+1\ge 3$, Li, Liu, and
Zhang \cite{LLZStability} showed that every $H$-free
graph $G$ with $m$ edges satisfies $\rho^{2}(G)\le \big(1-1/r+o(1)\big)2m$.
For any 1-color-critical graph $H$ with $\chi(H)=r+1\ge 4$, 
the same authors removed the error term and determined when equality holds (see Theorem \ref{thm15}).

\begin{theorem}(\cite{LLZColorCritical}).\label{thm15}
Let $H$ be a 1-color-critical graph with $\chi(H)=r+1\ge 4$. 
For sufficiently large $m$, if $G$ is an $H$-free graph with $m$ edges, then
$\rho^{2}(G)\le(1-1/r)2m,$
with equality if and only if $G$ is a regular complete $r$-partite graph.
\end{theorem}

We extend this study to $q$-color-critical graph families
$\mathcal{H}$ with $q\ge 2$ and $\chi(\mathcal{H})=r+1\geq4$. 
For all sufficiently large $m$, we establish an upper bound on the spectral radius of 
$\mathcal{H}$-free graphs with $m$ edges and characterize the graphs attaining equality.
For each positive integer $t$, define
$G_{q,r,t}=K_{q-1}\vee T_r(rt)=K_{q-1}\vee K_{t,\dots,t},$
where $K_{t,\dots,t}$ denotes the balanced complete $r$-partite graph with each part of size $t$. Let
$m_t=e(G_{q,r,t})=\binom{r}{2}t^2+r(q-1)t+\binom{q-1}{2}.$

\begin{theorem}\label{thm5}
Let $q\ge 2$ and let $\mathcal{H}$ be a $q$-color-critical graph family with
 $\chi(\mathcal{H})=r+1\geq4$. If $G$ is an $\mathcal{H}$-free graph
with $m$ edges and $m$ is sufficiently large, then
\[
    \rho^2(G)-\big((r-1)t+q-2\big)\rho(G)
    \le (r+q-2)t,
\]
where $t$ is the unique integer satisfying
$m_{t-1}<m\le m_t$. Equality holds if and only if $G\cong G_{q,r,t}$.
\end{theorem}

Although much progress has been made on the Brualdi--Hoffman--Tur\'{a}n problem in recent years, 
it remains generally open to determine the maximum spectral radius of $\mathcal{H}$-free graphs with a prescribed number of edges 
when $\mathcal{H}$ is a generalized color-critical family.
While the edge-spectral stability theorem of Li, Liu, and Zhang \cite{LLZStability} furnishes a powerful tool for spectral extremal problems, 
its $o(m)$ edit-distance bound by itself is insufficient to locate the $q-1$ distinguished vertices of the candidate extremal graph.
 The reason is that the number of edges incident to these vertices is only $\Theta(\sqrt{m})$.
Furthermore, the fixed-edge-count constraint adds an extra layer of difficulty to characterizing the extremal graphs. 
To address these obstacles, we combine the edge-spectral stability method with the $\eta$-core method and employ estimates for weighted walk counts to carry out the proof.

\section{Preliminaries}
Let $[r]=\{1,\ldots,r\}$. 
For any two disjoint vertex subsets $U,V\subseteq V(G)$, 
let $e_G(U,V)$ denote the number of edges of $G$ with one endpoint in $U$ and the other in $V$.
The following notation will be used to 
state a crucial edge-spectral stability result due to Li, Liu, and Zhang {\cite{LLZStability}}.
Let $G$ and $H$ be graphs, possibly with distinct vertex sets.
The distance between $G$ and $H$ is defined as
$
d(G,H):=|E(G)\setminus E(H)|+|E(H)\setminus E(G)|
$,
which counts the minimum number of edge modifications 
(additions or deletions) needed to transform $H$ into $G$.
For a vertex set $C$, denote by $T_{C,r}$ the $r$-partite Tur\'{a}n graph on $C$.

\begin{lemma}(Li, Liu, and Zhang~{\cite{LLZStability}}).\label{lem-2.1}
Let $H$ be a graph with $\chi(H)=r+1\geq 3$. For every $\varepsilon>0$, 
there exist $\delta>0$ and $m_0$ depending only on $H$ and $\varepsilon$ such that the following holds. 
If $G$ is an $H$-free graph with $m\geq m_0$ edges and $\rho^{2}(G)\geq (1\!-\!1/r\!-\!\delta)2m$, then

(i) If $r=2$, then there exist disjoint vertex sets $A,B\subseteq V(G)$ such that $d(G,K_{A,B})\leq\varepsilon m$.

(ii) If $r\geq3$, then there exist a vertex set $C\subseteq V(G)$ 
and an $r$-partite Tur\'{a}n graph $T_{C,r}$ on $C$ such that $d(G,T_{C,r})\leq\varepsilon m$.

\end{lemma}

For every vertex $v\in V(G)$, define $N_{G}(v)$ to be the set of neighbors of $v$ in $G$.

\begin{lemma}\label{lem-2.2}
Let $r$ and $h$ be fixed positive integers. 
Let $C_1,\dots,C_r$ be pairwise disjoint vertex subsets of \(V(G)\), 
and for each $i\in[r]$ let $\widetilde{C}_i \subseteq C_i$. 
Suppose there is a sequence $\mu_t \to 0$ such that, 
for all distinct $i,j\in[r]$ and every $v \in \widetilde{C}_i$, 
$
\big|C_j \setminus N_{G}(v)\big| \le \mu_t t.
$
Let \(S_i \subseteq \widetilde{C}_i\) for each \(i\in[r]\), 
and assume moreover that $|S_i| \ge \alpha t$ for all $i \in [r]$,
where \(\alpha>0\) is a constant independent of $t$.
Then, for all sufficiently large $t$, 
there exist subsets \(W_1\subseteq S_1,\ \dots,\ W_r\subseteq S_r\), each of size $h$, 
such that every vertex of \(W_i\) is adjacent to every vertex of \(W_j\) for all distinct \(i,j\in[r]\).
\end{lemma}

\begin{proof}
We choose the sets \(W_1,\dots,W_r\) successively. 
Since \(|S_1|\ge \alpha t\ge h\), 
we may take \(W_1\) to be an arbitrary $h$-element subset of \(S_1\).

For \(2\le i\le r\), suppose that \(W_1,\dots,W_{i-1}\) have already been chosen. 
To ensure that the $h$ vertices to be chosen for \(W_i\) 
are adjacent to every vertex of \(W_1\cup\cdots\cup W_{i-1}\), set
$
S_i' := S_i \cap \bigcap_{j=1}^{i-1} \bigcap_{v\in W_j} N_{G}(v).
$
Note that each previously chosen vertex $v \in W_j \subseteq \widetilde{C}_j$ has at most $\mu_t t$ non-neighbors in $C_i$. 
Thus,
\[
\begin{aligned}
\big|S_i'\big|
&\ge
\big|S_i\big|-
\sum_{j=1}^{i-1}\sum_{v\in W_j}
\!\big|S_i\setminus N_{G}(v)\big|
\ge
\alpha t\!-\!(i\!-\!1)h\mu_t t
\ge
\alpha t\!-\!(r\!-\!1)h\mu_t t.
\end{aligned}
\]
Since $r$, $h$, and $\alpha$ are fixed and $\mu_t \to 0$, for all sufficiently large $t$ we have
$(r-1)h\mu_t\le\frac{\alpha}{2}$,
$\frac{\alpha}{2}t\ge h$,
and therefore
$
|S_i'|\ge\frac{\alpha}{2}t\ge h.
$
Hence, we may take \(W_i\) to be any $h$-element subset of \(S_i'\), 
and by the definition of \(S_i'\) every vertex of \(W_i\) is adjacent to all previously chosen vertices.
Repeating this argument for $i=2,\dots,r$,
we obtain the desired conclusion.
\end{proof}

For every integer \(r\ge2\), set \(\theta_{r}:=2(1-1/r)\).

\begin{lemma}(\cite{Nikiforov2002}).\label{lem-2.3} 
If $G$ does not contain $K_{r+1}$, then
$
\rho^{2}(G) \le \theta_re(G).
$
\end{lemma}

We next introduce the definition of the \emph{$\eta$-core} and the associated estimates.

\begin{definition}\label{defi2}(Fang, Lin, and Zhai \cite{FangLinZhai}).
For a graph $G$ with $e(G)\geq1$, let
$\Phi(G):=\rho(G)\big/\sqrt{e(G)}.$ For $0<\eta<1/5$, 
we define an edge-induced subgraph $G'\subsetneq G$ to be \emph{$\eta$-dense} in $G$ if the following two conditions hold:
\vspace{1mm}

(i) $(1-\eta)e(G)<e(G')<e(G)$;

(ii) $\Phi(G')-\Phi(G)\ge \eta\big(e(G)-e(G')\big)\big/\big(2e(G)\big).$
\vspace{1mm}

\noindent An \emph{$\eta$-core} is a graph with no isolated vertices that contains no proper \emph{$\eta$-dense} subgraph.
\end{definition}

The proof of Lemma~4.4 in \cite{FangLinZhai} yields the following lemma.

\begin{lemma}\label{lem-2.7}(Fang, Lin, and Zhai \cite{FangLinZhai}).
Let $H$ be an $\eta$-core with $h=e(H)\geq 1$, and let
$\boldsymbol{x}=(x_v)$ be a nonnegative unit eigenvector corresponding to $\rho(H)$.
If $\rho(H)\geq \sqrt{h}$, then every vertex $v\in V(H)$ with
$d_H(v)<\eta h$ satisfies
$2h x_v^2\ge(1-2\eta)d_H(v)$.
\end{lemma}

Denote by $\|\boldsymbol{x}\|_{2}$ the Euclidean norm of a vector $\boldsymbol{x}$. 
Given a nonnegative integer $\ell$, 
let $w^{(\ell)}(G)$ be the number of walks of length $\ell$ in a graph $G$.
Clearly, $w^{(\ell)}(G)=\mathbf{1}^{\mathsf T}A(G)^{\ell}\mathbf{1}$
for the all-$1$ vector \(\mathbf{1}\), so that 
$w^{(0)}(G)=|V(G)|$ and $w^{(1)}(G)=2e(G)$.
More generally, 
let $\boldsymbol \alpha=(\alpha_u)_{u\in V(G)}$ be a nonnegative vector.
We assign the weight \(\alpha_{u_0}\alpha_{u_\ell}\) to each walk \(u_0u_1\ldots u_\ell\) of length \(\ell\) in $G$ 
and let \(w_{\boldsymbol{\alpha}}^{(\ell)}(G)\) denote the total weight of all such walks (see  \cite{TW2014}), 
so that \(w_{\boldsymbol{\alpha}}^{(\ell)}(G)=\boldsymbol{\alpha}^{\mathsf T}A(G)^{\ell}\boldsymbol{\alpha}\).
In particular, \(w_{\boldsymbol{\alpha}}^{(0)}(G)=\|\boldsymbol{\alpha}\|_{2}^{2}\) and \(w_{\mathbf{1}}^{(\ell)}(G)=w^{(\ell)}(G)\).

\begin{lemma}\label{lem-2.8}
Let $G$ be a graph, and let $W$ be a nonempty proper subset of $V(G)$. Set $F=G-W$, 
and let $B$ be the submatrix of $A(G)$ whose rows and columns are indexed by $W$ and $V(F)$, respectively.
Suppose $\rho(G)>\rho(F)$.
Based on the vertex partition $V(G)=W \cup V(F)$,
let $(\boldsymbol y^{\mathsf T},\boldsymbol w^{\mathsf T})^{\mathsf T}$ be a nonnegative eigenvector of $G$ corresponding to $\rho(G)$ with $\|\boldsymbol y\|_2=1$, 
and set $\boldsymbol \alpha=B^{\mathsf T}\boldsymbol y$. Then
$$\rho(G)=\boldsymbol y^{\mathsf T}A(G[W])\boldsymbol y+\sum_{\ell=0}^{\infty}w_{\boldsymbol \alpha}^{(\ell)}(F)\big/\rho^{\ell+1}(G).$$
\end{lemma}

\begin{proof}
Let $\boldsymbol{x}=(\boldsymbol{y}^{\mathsf{T}},\boldsymbol{w}^{\mathsf{T}})^{\mathsf{T}}$.
The eigen-equation $A(G)\boldsymbol{x}=\rho(G)\boldsymbol{x}$ then yields
$\rho(G)\boldsymbol y =A(G[W])\boldsymbol y+B\boldsymbol w,$ and $
\rho(G)\boldsymbol w =B^{\mathsf T}\boldsymbol y+A(F)\boldsymbol w$.
Since $\rho(G)>\rho(F)$, 
the matrix $\rho(G)I-A(F)$ is invertible, 
and the second equation gives $\boldsymbol{w}=(\rho(G)I-A(F))^{-1}B^{\mathsf{T}}\boldsymbol{y}$. 
If $\boldsymbol{y}=\boldsymbol{0}$, 
then $\boldsymbol{w}=\boldsymbol{0}$ 
and hence $\boldsymbol{x}=\boldsymbol{0}$, 
a contradiction. 
Thus, $\boldsymbol{y}\ne\boldsymbol{0}$, 
and we may rescale $\boldsymbol{x}$ 
so that $\|\boldsymbol{y}\|_{2}=1$.

Combining the second equation with the Neumann series expansion, we obtain
$$\boldsymbol w
=(\rho(G)I-A(F))^{-1}\boldsymbol \alpha
=\sum_{\ell=0}^{\infty}
A^\ell(F)\boldsymbol \alpha\big/\rho^{\ell+1}(G).$$
Taking the inner product of the first equation with $\boldsymbol{y}$ yields
$\rho(G)
=\boldsymbol y^{\mathsf T}A(G[W])\boldsymbol y
+\boldsymbol y^{\mathsf T}B\boldsymbol w$.
Using $\boldsymbol{y}^{\mathsf{T}}B=\boldsymbol{\alpha}^{\mathsf{T}}$, the series expansion for
$\boldsymbol{w}$ and the definition of $w_{\boldsymbol{\alpha}}^{(\ell)}(F)$, we deduce that
\begin{equation}
\rho(G)
=\boldsymbol y^{\mathsf T}A(G[W])\boldsymbol y
+\boldsymbol \alpha^{\mathsf T}\boldsymbol w
=\boldsymbol y^{\mathsf T}A(G[W])\boldsymbol y
+\sum_{\ell=0}^{\infty}w_{\boldsymbol \alpha}^{(\ell)}(F)\big/\rho^{\ell+1}(G).
\notag
\end{equation}
This completes the proof.
\end{proof}

\section{Proof of Theorem \ref{thm5}}\label{sec3}

Let $G$ be an $\mathcal{H}$-free graph with $m$ edges, 
where $m$ is sufficiently large. 
Let $t$ be the unique positive integer
satisfying $m_{t-1}<m\le m_t$.
It follows from $m_{t-1}<m\le m_t$ and the definition of $m_{t}$ that
 $m=\binom{r}{2}t^2+O(t).$
We first claim that $G_{q,r,t}$ is $\mathcal{H}$-free. 

Suppose to the contrary that $G_{q,r,t}$ contains a copy $H'$ of some member $H\in\mathcal{H}$. 
Since $|V(H')\cap V(K_{q-1})|\le q-1\le|V(H')|$,
we may choose a set $T\subseteq V(H')$ with 
$V(H')\cap V(K_{q-1})\subseteq T$ and $|T|=q-1.$
Then
$H'-T\subseteq G_{q,r,t}-V(K_{q-1})=K_{t,\ldots,t},$
where $K_{t,\ldots,t}$ has $r$ parts, and hence $\chi(H'-T)\le r$. 
On the other hand, $H'\cong H$ and $|T|=q-1$, 
so condition (i) of Definition~\ref{defi} gives $\chi(H'-T)\ge r+1$, a contradiction. 
Therefore, $G_{q,r,t}$ is $\mathcal{H}$-free.

Condition (ii) of Definition~\ref{defi} states that
there exist a graph $H\in\mathcal{H}$ and a proper $(r+1)$-coloring of $H$ 
whose first two color classes induce a subgraph consisting of a matching of size $q$ together with possibly some isolated vertices. 
Fix such an $H$ and such a coloring.
This coloring uses $r+1$ colors, so $\chi(H)\le r+1$. Meanwhile, $H\in\mathcal{H}$ gives
$\chi(H)\ge\chi(\mathcal{H})=r+1$.
Hence, $\chi(H)=r+1$. 
Given that $G$ is $\mathscr{H}$-free and $H\in\mathscr{H}$, $G$ is
$H$-free.
A direct calculation shows that $\rho(G_{q,r,t})$ is the unique positive root of the equation
$x^2-((r-1)t+q-2)x-(r+q-2)t=0$.
Since $\rho(G)\ge0$, the inequality we need to prove is equivalent to 
$\rho(G)\le \rho(G_{q,r,t})$. Hence, it suffices to show that 
$\rho(G)\ge \rho(G_{q,r,t})$ forces $m=m_t$ and $G\cong G_{q,r,t}$.

Since $G_{q,r,t}$ contains the $(r-1)t$-regular graph $T_r(rt)$,
$\rho(G_{q,r,t})\ge (r-1)t.$
Together with
\begin{equation}\label{eq200}
\rho^{2}(G_{q,r,t})-\big((r-1)t+q-2\big)\rho(G_{q,r,t})-(r+q-2)t=0,
\end{equation}
this gives
$\rho(G_{q,r,t})-(r-1)t = \frac{r(q-1)t}{\rho(G_{q,r,t})-q+2}=O(1).$
Substituting \(\rho(G_{q,r,t})=(r-1)t+O(1)\) back into (\ref{eq200}) then yields
\begin{equation}\label{eq99*}
\rho(G_{q,r,t}) =(r\!-\!1)t+\frac{r(q\!-\!1)}{r\!-\!1}+O(t^{-1}).
\end{equation}

Assume $\rho(G)\geq\rho(G_{q,r,t})$. 
Fix $0<\varepsilon<\min\{1/(8q),(r\!-\!1)/(1000r)\}$, 
and let $\eta=\varepsilon/(4(r\!-\!1))$. Set $G_0=G$.
If $G$ is itself an $\eta$-core, set $\ell=0$. 
Otherwise, whenever $G_i$ is not an $\eta$-core, 
choose an $\eta$-dense subgraph $G_{i+1}\subsetneq G_i$. 
Since $G_{i+1}$ is an edge-induced subgraph of $G_i$, 
it has no isolated vertices. 
Moreover, the number of edges strictly decreases at each step, 
so the procedure terminates after finitely many steps. 
Since a further step is taken precisely when the current graph is not an $\eta$-core, 
the terminal graph $G_\ell$ is an $\eta$-core.
In both cases, write $G''=G_\ell$.

We next check that $G''$ satisfies the hypotheses of Lemma~\ref{lem-2.1}. 
Definition~\ref{defi2} gives $(1\!-\!\eta)e(G_i)<e(G_{i+1})<e(G_i)$ and
$\Phi(G_{i+1})-\Phi(G_i)
\ge \frac{\eta}{2e(G_{i})}\big(e(G_i)\!-\!e(G_{i+1})\big).$
Summing over $0\le i<\ell$ and using $e(G_i)\le m$, we obtain
\begin{equation}\label{eq99}
\Phi(G'')-\Phi(G)
\ge \frac{\eta}{2m}\big(m-e(G'')\big).
\end{equation}
Moreover, $\log \xi=\int_1^\xi \frac{1}{x}\,dx \le \int_1^\xi 1\,dx=\xi-1$  for every $\xi>1$. 
For each $0\le i<\ell$, set $\xi=e(G_i)/e(G_{i+1})$.
Then $\xi>1$ and
$\log \xi\leq \xi-1=\big(e(G_i)\!-\!e(G_{i+1})\big)\big/e(G_{i+1})$.
Thus,
\begin{equation}
\log\frac{m}{e(G'')}
=\sum_{i=0}^{\ell\!-\!1}\log\frac{e(G_i)}{e(G_{i+1})}
\le \frac{1}{1\!-\!\eta}\sum_{i=0}^{\ell\!-\!1}
              \frac{e(G_i)\!-\!e(G_{i+1})}{e(G_i)}
\le \frac{2\bigl(\Phi(G'')\!-\!\Phi(G)\bigr)}{\eta(1\!-\!\eta)}.
\notag
\end{equation}
From $\rho^{2}(G'')\le\operatorname{tr}(A(G'')^2)=2e(G'')$,
we know that $\Phi(G'')=\rho(G'')/\sqrt{e(G'')}\le\sqrt2$.
Hence, $m/e(G'')$ is bounded, 
so $e(G'')=\Theta(m)$. 
Combining \eqref{eq99} with $e(G'')\le m$ gives $\Phi(G'')\geq\Phi(G)$. 
Since $\rho(G)\geq\rho(G_{q,r,t})\geq(r-1)t$ and $m\leq m_t$, we have
\begin{equation}
\frac{\rho^{2}(G'')}{2e(G'')}
\geq\frac{\rho^{2}(G)}{2m}
\geq\frac{\rho^{2}(G_{q,r,t})}{2m_t}
\geq\frac{(r\!-\!1)^2t^2}{2m_t}
=1-\frac1r+O(t^{-1}).
\notag
\end{equation}
As $G''$ is $H$-free and $e(G'')$ is sufficiently large, Lemma~\ref{lem-2.1} applies to $G''$.

Among all $r$-partite Tur\'{a}n graphs whose vertex set is a subset of $V(G'')$, 
choose $T_t$ to minimize the edit distance from $G''$. 
Let $C=V(T_t)$, and let $C_1,\dots,C_r$ be the $r$ parts of $T_t$. 
Combining (ii) of Lemma \ref{lem-2.1} with the choice of $T_t$ gives
$d(G'',T_t)=o(e(G''))$. Hence, $e(T_t)=(1+o(1))e(G'')$.

For a real matrix $A$, write \(\|A\|_{\mathrm{op}}\) and \(\|A\|_{\mathrm{F}}\) for the operator norm 
induced by the Euclidean norm and for the Frobenius norm, respectively.
To compare \(A(G'')\) with \(A(T_t)\),
we regard \(A(T_t)\) as the adjacency matrix of the graph obtained from \(T_t\) 
by adjoining the vertices in \(V(G'')\setminus C\) as isolated vertices.
With this convention,
\begin{equation}
\big|\rho(G'')\!-\!\rho(T_t)\big|
\le \big\|A(G'')\!-\!A(T_t)\big\|_{\mathrm F}
=\sqrt{2d(G'',T_t)}=o\big(\sqrt{e(G'')}\big).
\notag
\end{equation}
Dividing the display above by $\sqrt{e(G'')}$ 
and applying Lemma~\ref{lem-2.3} together with $e(T_t)=(1+o(1))e(G'')$, 
we obtain $\Phi(G'')\leq\sqrt{\theta_r}+o(1)$.
On the other hand, \(\rho(G)\ge\rho(G_{q,r,t})\) and \(m\le m_t\), so \eqref{eq99*} and the definition of $m_t$ give
$\Phi(G)\ge\frac{\rho(G_{q,r,t})}{\sqrt{m_t}}=\sqrt{\theta_r}+O(t^{-1}).$
Together with \eqref{eq99} and the upper bound \(\Phi(G'')\le\sqrt{\theta_r}+o(1)\), this yields
\begin{equation}
0\leq\frac{\eta}{2m}(m-e(G''))
\leq\Phi(G'')-\Phi(G)
\leq\Phi(G'')-\frac{\rho(G_{q,r,t})}{\sqrt{m_t}}
=o(1).
\notag
\end{equation}
Since $\eta$ is a positive constant and $m=\binom{r}{2}t^{2}+O(t)$,
\begin{equation}\label{eq102*}
e(G'')=(1-o(1))m=\binom{r}{2}t^{2}+o(t^{2}).
\end{equation}
Therefore,
\begin{equation}\label{eq102}
  \Phi(G'')
  =\sqrt{\theta_r}+o(1) \quad \mbox{and}\quad \rho(G'')=(r-1+o(1))t.
\end{equation}

From $e(T_t)=(1+o(1))e(G'')$ and \eqref{eq102*}, we get
$e(T_t)
=\binom{r}{2}t^2+o(t^2).$
Since any two parts of the Turán graph $T_t$ differ in size by at most one, we have
$
|C_i|=\frac{1}{r}|C|+O(1)
$
for every $i\in[r]$. Hence,
$
e(T_t)=\frac12(|C|^2\!-\!\sum_{i=1}^r|C_i|^2)
=\frac{r-1}{2r}|C|^2+O(1).
$
Combining \(e(T_t)=\binom{r}{2}t^2+o(t^2)\) with \(e(T_t)=\frac{r-1}{2r}|C|^2+O(1)\) yields
\begin{equation}\label{eq3}
|C|=\big(r+o(1)\big)t.
\end{equation}
Consequently, for every $i\in[r]$,
\begin{equation}\label{eq4}
|C_i|=\big(1+o(1)\big)t.
\end{equation}

Multiplying both sides of (\ref{eq99}) by $\sqrt{e(G'')}$ and using $\rho(G)\geq\rho(G_{q,r,t})$, we get
\begin{equation}\label{eq201}
\rho(G'')\ge \sqrt{\frac{e(G'')}{m}}\,\rho(G_{q,r,t})
 +\frac{\eta\sqrt{e(G'')}}{2m}\bigl(m-e(G'')\bigr).
\end{equation}
Since $e(G'')/m\to 1$ and $m/t^2\to\binom{r}{2}$, we have
$t\sqrt{e(G'')}\big/m\to 1\big/\sqrt{\binom{r}{2}}>1/r$.
Combining \eqref{eq99*} with $\sqrt{\theta_rm_t} =(r-1)t+q-1+O(t^{-1})$
and using $m\le m_t$, we obtain
\begin{equation}
\rho(G_{q,r,t})\!-\!\sqrt{\theta_rm}
\geq\rho(G_{q,r,t})\!-\!\sqrt{\theta_rm_t}
=\frac{q\!-\!1}{r\!-\!1}+O(t^{-1}).
\notag
\end{equation}
We subtract $\sqrt{\theta_{r}e(G'')}$ from both sides of \eqref{eq201} and apply the
estimate above. Then, for all sufficiently large $t$, \eqref{eq102*} and the
inequality $t\sqrt{e(G'')}\big/m>1/r$ yield
\begin{equation}\label{eq100}
\rho(G'')\!-\!\sqrt{\theta_re(G'')}
\ge \frac{q\!-\!1}{r\!-\!1}\!+\!\frac{\eta}{2rt}\big(m-e(G'')\big)\!-\!o(1).
\end{equation}
Finally, $d(G'',T_t)=o(e(G''))$ and $e(G'')\le m=O(t^2)$ together imply that
\begin{equation}\label{eq101}
d(G'',T_t)=o(t^2).
\end{equation}

Set $\beta=1/\sqrt{rt}$, 
and let $\boldsymbol{x}=(x_v)_{v\in V(G'')}$ be a nonnegative unit eigenvector 
 corresponding to $\rho(G'')$. 
For $U\subseteq V(G'')$, denote by $\mathbf{1}_U\in\mathbb{R}^{V(G'')}$ the indicator vector of $U$. 
Our next goal is to show that $\|\boldsymbol{x}-\beta\mathbf{1}_C\|_2=o(1).$ 
Since \(\|A\|_{\mathrm{op}}\le\|A\|_{\mathrm{F}}\), \eqref{eq101} gives
$$
\big\|A(G'')-A(T_t)\big\|_{\mathrm{op}}
\leq \big\|A(G'')-A(T_t)\big\|_F
=\sqrt{2d(G'',T_t)}
=o(t).
$$
The Cauchy--Schwarz inequality and the definition of the operator norm then yield
$\big|\boldsymbol{x}^{\mathsf T}(A(G'')\!-\!A(T_t))\boldsymbol{x}\big|= o(t).$
Combining this with \eqref{eq102}, we get
$\boldsymbol{x}^{\mathsf T}A(T_t)\boldsymbol{x}=\rho(G'')+o(t)=(r-1)t+o(t)$.
On the other hand, $T_t$ is the $r$-partite Tur\'{a}n graph with parts $C_1,\dots,C_r$, 
so two applications of the Cauchy--Schwarz inequality give
\begin{equation*}
\boldsymbol{x}^{\mathsf T}A(T_t)\boldsymbol{x}
=\big(\sum_{v\in C}x_v\big)^2
-\sum_{i=1}^{r}\big(\sum_{v\in C_i}x_v\big)^2\leq(1\!-\!\frac{1}{r})
\big(\sum_{v\in C}x_v\big)^2
\leq (1\!-\!\frac{1}{r})|C|.
\end{equation*}
Dividing by $(r-1)t$ turns this into
$\boldsymbol{x}^{\mathsf T}A(T_t)\boldsymbol{x}\big/((r-1)t)
\le (\beta\sum_{v\in C}x_v)^2
\le |C|\big/(rt).$
The left side tends to $1$ in view of \(\boldsymbol{x}^{\mathsf T}A(T_t)\boldsymbol{x}=(r-1)t+o(t)\), 
while \eqref{eq3} makes the right side tend to $1$. 
Hence, $\beta\sum_{v\in C}x_v\rightarrow 1$, 
and consequently
$$\big\|\boldsymbol{x}-\beta\mathbf{1}_C\big\|_2^2
=1+|C|\beta^{2}-2\beta\sum_{v\in C}x_v = o(1).$$

For $v\in V(G'')$ and $U\subseteq V(G'')$, let $N_U(v):=N_{G''}(v)\cap U$. 
When no confusion can arise, we write $N(v)=N_{G''}(v)$ and $d(v)=d_{G''}(v)$ for $v\in V(G'')$.
Fix $v\in V(G'')$.
In view of \eqref{eq3} and \eqref{eq101}, 
the number of neighbors of $v$ in $G''$ satisfies
\begin{equation}
\big|N(v)\big|
=\big|N_{C}(v)|+|N(v)\setminus C\big|
\le \big|C\big|+\big|E(G'')\setminus E(T_t)\big|=o(t^{2}).
\notag
\end{equation}
It follows from (\ref{eq102*}) that  $|N(v)|/e(G'')=o(1)$, uniformly for $v\in V(G'')$. 
In particular, for all sufficiently large $t$ and every $v\in V(G'')$, we have $|N(v)|<\eta e(G'')$.
For $r\ge3$, \eqref{eq102} gives $\Phi(G'')>1$ and hence $\rho(G'')>\sqrt{e(G'')}$.
Combining Lemma~\ref{lem-2.7} with the eigenvalue equation at $v$ and the Cauchy--Schwarz inequality, we deduce
\begin{equation}
\sqrt{\frac{(1\!-\!2\eta)\rho^{2}(G'')}{2e(G'')}}
\le \frac{\rho(G'')x_v}{\sqrt{|N(v)|}}
\le \frac{\beta |N_{C}(v)|}{\sqrt{|N(v)|}}+
       \big\|\boldsymbol{x}-\beta\mathbf1_C\big\|_2
\le \beta\sqrt{|N_{C}(v)|}+o(1),
\notag
\end{equation}
since \(\|\boldsymbol{x}-\beta\mathbf{1}_{C}\|_{2}=o(1)\).
With \eqref{eq102} and $2\eta(r-1)=\varepsilon/2$, the inequality above gives
\begin{equation}\label{eq103}
\big|N(v)\big|\ge \big|N_{C}(v)\big|\ge\big((1\!-\!2\eta)(r\!-\!1)\!-\!o(1)\big)t
>\big(r\!-\!1\!-\!\varepsilon\big)t.
\end{equation}

Let $R=V(G'')\setminus C$. 
Since $C=V(T_t)$, 
every edge of $G''$ incident with a vertex of $R$ lies outside $E(T_t)$ 
and therefore belongs to $E(G'')\setminus E(T_t)$.
The estimate (\ref{eq101}) then gives
\begin{equation}
 \sum_{v \in R}d(v) \leq 2\big|E(G'')\setminus E(T_t)\big|\leq 2d(G'',T_t)=o(t^2).
\notag
\end{equation}
Meanwhile, inequality \eqref{eq103} gives $d(v)> (r-1-\varepsilon)t$ for every $v\in R$.
Summing over
$R$ and invoking the estimate $\sum_{v\in R}d(v)=o(t^2)$ above, we obtain
$(r-1-\varepsilon)t\,|R|=o(t^2)$. 
Note that $r-1-\varepsilon>0$ is fixed. Hence,
$|R|=o(t)$.
Combining this with (\ref{eq3}), we conclude that $|V(G'')|=|C|+|R|=(r+o(1))t$.
Let $\varepsilon_t:=\sqrt{d(G'',T_t)+1}/t$.
It follows from (\ref{eq101}) that $\varepsilon_t\to0$.
For every $i\in[r]$, we define
$\widetilde C_i:=
\{v\in C_i:
\max_{j\ne i}|C_j\setminus N(v)|\le\varepsilon_t t
\}.$
We refer to the vertices of $\widetilde C_i$ as typical vertices.

We now show that $|C_i\setminus\widetilde C_i|=o(t)$ for every $i\in[r]$.
Indeed, if $v\in C_i\setminus\widetilde C_i$, then there is some $j\ne i$ with $|C_j\setminus N(v)|>\varepsilon_t t$. Thus,
\begin{equation}
\varepsilon_t t \sum_{i=1}^r \big|C_i\setminus\widetilde C_i\big|
\le \sum_{i=1}^r \sum_{v\in C_i}
     \sum_{j\ne i}\big|C_j\setminus N(v)\big|
= 2\big|E(T_t)\setminus E(G'')\big|
 \le 2d(G'',T_t).
\notag
\end{equation}
As $d(G'',T_t)<(\varepsilon_t t)^2$ and $\varepsilon_t\to 0$,  it follows that
$\sum_{i=1}^r |C_i\setminus\widetilde C_i|
\le 2d(G'',T_t)\big/(\varepsilon_t t)
\le 2\varepsilon_t t=o(t).$

In view of $\|\boldsymbol{x}-\beta\mathbf{1}_C\|_2=o(1)$ and $|R|=o(t)$,
the triangle inequality yields
$
\|\boldsymbol{x}-\beta\mathbf{1}_{V(G'')}\|_2
\le\|\boldsymbol{x}-\beta\mathbf{1}_C\|_2+\beta\sqrt{|R|}=o(1).
$
Recall that $|V(G'')|=|C|+|R|=(r+o(1))t$.
Together with (\ref{eq102}), this gives
$
\rho(G'')\beta=\frac{r-1+o(1)}{\sqrt r}\sqrt t=\Theta(\sqrt t).
$
Combining the eigenvalue equation at $v$ with the Cauchy--Schwarz inequality, we obtain, uniformly over $v\in V(G'')$,
\begin{equation}
\big|\rho(G'')x_v\!-\!\beta d(v)\big|
=\big|\!\!\sum_{u\in N(v)}\!\!(x_u\!-\!\beta)\big|
\le\sqrt{|V(G'')|}\,\big\|\boldsymbol{x}\!-\!\beta\mathbf{1}_{V(G'')}\big\|_2=o(\sqrt t).
\notag
\end{equation}
Dividing the above inequality by $\rho(G'')\beta$ and using both (\ref{eq102}) and $d(v)=O(t)$, we arrive at
\begin{equation}\label{eq110}
\frac{x_v}{\beta}=\frac{d(v)}{\rho(G'')}+o(1)
=\frac{d(v)}{(r-1)t}+o(1).
\end{equation}

Let
$
S''
:=\big\{
v\in V(G''):
|N_{C_i}(v)|\ge\varepsilon t \text{ for every }i\in[r]
\big\}
$
and $h=|V(H)|$.

\begin{claim}\label{claim3.4}
$
|S''|=O_{H,\varepsilon}(1).
$
\end{claim}

\begin{proof}
Fix $v\in S''$.
With \(\varepsilon>0\) a constant and \(h=|V(H)|\) fixed, 
the definition of \(S''\) ensures that $|N_{C_i}(v)|\ge\varepsilon t\ge h$
for every \(i\in[r]\) and all sufficiently large $t$. 
For each \(i\in[r]\), choose an $h$-element subset 
\(W_i\) of \(N_{C_i}(v)\).
The number of tuples $(W_1,\ldots,W_r)$ obtained in this way is thus
$\prod_{i=1}^{r}\binom{|N_{C_i}(v)|}{h}$,
which is at least $\binom{\lfloor\varepsilon t\rfloor}{h}^{r}$.

In view of (\ref{eq101}), $T_t$ has only $o(t^2)$ edges absent from $G''$. 
Fix one such edge $uw$, where $u\in C_i$, $w\in C_j$ and $i\neq j$. 
Any tuple $(W_1,\ldots,W_r)$ containing both endpoints of this missing edge 
must satisfy $u\in W_i$ and $w\in W_j$.
It follows from (\ref{eq4}) that every part has size $O(t)$.
Thus, with $u$ and $w$ fixed, 
there are $O(t^{rh-2})$ choices for the remaining $rh-2$ vertices.
Summing over all missing cross edges, at most $o(t^2)\cdot O(t^{rh-2})=o(t^{rh})$ tuples 
contain a missing cross edge.
Thus for every $v\in S''$, the number of tuples $(W_1,\ldots,W_r)$ whose edges between distinct $W_i$ and $W_j$ all lie in $G''$ is at least 
$ \binom{\lfloor\varepsilon t\rfloor}{h}^{r}\!-\!o(t^{rh}) =(\frac{\varepsilon^{rh}}{(h!)^{r}}+o(1))t^{rh}. $ 
Hence, for all sufficiently large $t$ and every $v\in S''$, 
there are at least $ct^{rh}$ tuples $(W_1,\ldots,W_r)$ all of whose cross edges lie in $G''$, where $c=c(H,\varepsilon)>0$.

Fix a tuple $(W_1,\ldots,W_r)$ with $W_i\subseteq C_i$, $|W_i|=h$, 
and every edge between $W_i$ and $W_j$ present in $G''$ for all $i\neq j$. 
Suppose $\bigcup_{i=1}^r W_i$ has at least $h$ common neighbors in $S''$, 
and let $Q$ consist of $h$ of them.  
Since $G''$ has no loops and the $W_i$ lie in distinct parts, 
the sets $Q,W_1,\ldots,W_r$ are pairwise disjoint.
Taking all edges between distinct parts among $Q,W_1,\ldots,W_r$ gives 
a complete $(r+1)$-partite subgraph of $G''$ with $h$ vertices in each part.
Since $\chi(H)=r+1$ and each part has size $h=|V(H)|$, 
the vertices of each color class of a proper $(r+1)$-coloring of $H$ 
can be mapped injectively into a distinct part.
Every edge of $H$ then joins two different classes, hence two different parts, and is present in $G''$. 
So $G''$ contains a copy of $H$, a contradiction.
Consequently, $\bigcup_{i=1}^r W_i$ has at most $h-1$ common neighbors in $S''$.

We count the pairs $(v,(W_1,\ldots,W_r))$ in two ways.
On the one hand, 
each $v\in S''$ is paired with at least $ct^{rh}$ tuples,
so the total number of pairs is at least $c|S''|t^{rh}$.
On the other hand, 
there are at most $\prod_{i=1}^{r}\binom{|C_i|}{h}$ possible tuples, 
and each of them is paired with at most \(h-1\) vertices of \(S''\).
Comparing the two bounds and using (\ref{eq4}), we get
$c|S''|t^{rh}
\le (h-1)\prod_{i=1}^{r}\binom{|C_i|}{h}
=O_H(t^{rh}).$
Dividing by $ct^{rh}$ and noting that $c=c(H,\varepsilon)>0$, we conclude that $|S''|=O_{H,\varepsilon}(1)$.
\end{proof}

Let $V:=V(G'')\setminus S''$.
For each $i\in[r]$, define
$V_i:=\{v\in V:|N_{C_i}(v)|<\epsilon t\}$.
Fix $v\in V$. 
The definition of $S''$ ensures an index $i\in[r]$ with $|N_{C_i}(v)|<\varepsilon t$. 
Taking (\ref{eq4}) and (\ref{eq103}) 
together with $N_{C_\ell}(v)\subseteq C_\ell$ for all $\ell\in[r]$, we get
\begin{equation}\label{eq24}
|N_{C_j}(v)|
\ge |N_C(v)|-|N_{C_i}(v)|
-\!\!\sum_{\ell\in[r]\setminus\{i,j\}}\!\!|C_\ell|
\ge \big(1-2\epsilon-o(1)\big)t>\epsilon t
\end{equation}
for each $j\neq i$.
In other words, $|N_{C_j}(v)|>\varepsilon t$ whenever $j\neq i$, 
so $i$ is the unique index satisfying
$|N_{C_i}(v)|<\varepsilon t$.
Hence, $V=V_1\cup\cdots\cup V_r$ is a partition.

We now prove that $\widetilde C_j\setminus S''\subseteq V_j$ for every $j\in[r]$.
Fix $j\in[r]$ and $v\in\widetilde C_j\setminus S''$. 
The definition of typical vertices and \eqref{eq4}, together with $\varepsilon_t\to0$, give 
$|N_{C_\ell}(v)|\ge |C_\ell|-\varepsilon_t t>\epsilon t$
for every $\ell\neq j$ and all sufficiently large $t$. 
Since $v\notin S''$, it follows that $|N_{C_j}(v)|<\varepsilon t$.
Hence, $v\in V_j$.

Fix $i\in[r]$. 
The inclusion $\widetilde C_i\setminus S''\subseteq V_i$ shows that
every vertex of $C_i\setminus V_i$ lies in $S''$ or outside $\widetilde C_i$,
and hence
$
C_i\setminus V_i
\subseteq S''\cup(C_i\setminus\widetilde C_i).
$
On the other hand, every vertex $v\in V_i\setminus C_i$
either lies outside $C$ or belongs to $C_j$ for some $j\ne i$.
In the latter case, $v\in C_j\setminus\widetilde C_j$.
Indeed, since $v\in V_i$, we have $v\notin S''$.
If $v\in\widetilde C_j$ for some $j\ne i$, then
$v\in\widetilde C_j\setminus S''\subseteq V_j$,
contradicting $V_i\cap V_j=\varnothing$.
Thus, $v\in C_j\setminus\widetilde C_j$, and hence
$
V_i\setminus C_i
\subseteq (V(G'')\setminus C)
\cup\bigcup_{j\ne i}(C_j\setminus\widetilde C_j).
$
Combining the two inclusions yields
\begin{equation}\label{eq25}
|V_i\setminus C_i|+|C_i\setminus V_i|
\le |V(G'')\setminus C|+|S''|
+\sum_{j=1}^r|C_j\setminus\widetilde C_j|
=o(t).
\end{equation}

The matching number of $G$, denoted $\nu(G)$, is the number of edges in a maximum matching.
\begin{claim}\label{claim3.5}
$
\nu\big(G''[V_{i}]\big)\le q-1
$
for every $i\in[r]$.
\end{claim}

\begin{proof}
Suppose to the contrary that $G''[V_{i}]$ contains a matching $M$ of size $q$ for some \(i\in[r]\). 
Let \(U:=V(M)\) denote the set of endpoints of the edges in $M$, so that \(|U|=2q\). 
For each \(j\ne i\), set
$
D_j:=C_j\cap\bigcap_{v\in U}N(v).
$
Applying the union bound to the sets $C_j\setminus N(v)$ for $v\in U$
and using (\ref{eq4}) and (\ref{eq24}), we obtain
$$|D_j|
\ge
|C_j|
-\sum_{v\in U}
\bigl(|C_j|-|N_{C_j}(v)|\bigr)
\ge(1-4q\varepsilon-o(1))t.$$
As \(\varepsilon<1/(8q)\), every \(D_j\) with \(j\ne i\) therefore has size linear in $t$. 
Set $D_i:=C_i\setminus U$.
Combining \(|U|=2q\) with (\ref{eq4}) then yields \(|D_i|=(1+o(1))t\). 
Thus,
$|D_j\cap\widetilde C_j| \ge |D_j|-|C_j\setminus\widetilde C_j| \ge t/3$
for all sufficiently large $t$ and every \(j\in[r]\). 
An application of Lemma \ref{lem-2.2} to the sets \(D_j\cap\widetilde C_j\) provides, 
for each \(j\in[r]\), a set $W_j\subseteq D_j\cap\widetilde C_j$ of size $h$ 
such that every vertex of \(W_j\) is adjacent to every vertex of \(W_\ell\) whenever \(j\ne\ell\). 
The definition of the \(D_j\) and this choice of the \(W_j\) ensure that 
\(U,W_1,\ldots,W_r\) are pairwise disjoint 
and that every vertex of $U$ is adjacent to every vertex of \(W_j\) for each \(j\neq i\).

Consider the fixed $(r+1)$-coloring of $H$. The edges between
its first two color classes form a matching of size $q$. 
Map these $q$ edges bijectively onto the edges of $M$, 
the remaining vertices of the first two color classes injectively into \(W_i\), 
and each of the other \(r-1\) color classes injectively into a distinct \(W_j\) with \(j\ne i\). 
Altogether, this gives a copy of $H$ in \(G''\), a contradiction. 
Consequently,
$
\nu(G''[V_{i}])\le q-1
$
for every $i\in[r]$.
\end{proof}

For each \(i\in[r]\), choose a maximum matching \(M_i\) in \(G''[V_{i}]\) 
and let \(T_i:=V(M_i)\) denote the set of its endpoints. 
Claim \ref{claim3.5} gives \(|M_i|\le q-1\), and hence \(|T_i|=2|M_i|\le 2(q-1)\). 
Finally, set $V_{i}^{'}:=V_{i}\setminus T_i$ and $S:= S^{''}\cup\bigcup_{i=1}^r T_i$.
\begin{claim}\label{claim3.6}
The vertex set of $G''$ has the disjoint decomposition
$
V(G'') = V_{1}' \cup\cdots\cup V_{r}'
\cup S
$
with the following properties.

(i) For each $i\in[r]$, the set $V_{i}'$ is independent and
$|V_{i}' \setminus C_i|+|C_i\setminus V_{i}'|=o(t)$. In particular, $|V_{i}'|=(1+o(1))t$.

(ii) For all distinct $i,j\in[r]$ and every $v\in V_{i}'$,
$
|N_{V_{j}'}(v)|\ge (1-2\varepsilon-o(1))t.
$
Moreover, the number of missing cross edges between distinct parts is
$
\sum_{1\le i<j\le r}
(|V_{i}'||V_{j}'|-e_{G''}(V_{i}',V_{j}'))=o(t^2).
$

(iii) We have $|S|=O_{H,\varepsilon}(1)$.
\end{claim}

\begin{proof}
In view of $V(G'')\setminus S''=V_1\cup\cdots\cup V_r$ and $V_i=V_i' \cup T_i$ for all $i\in[r]$,
the vertex set of $G''$ admits the disjoint decomposition $S\cup V_1'\cup\cdots\cup V_r'$.

(i) Suppose that \(G''[V_i']\) contains an edge $e$. 
Both endpoints of $e$ lie in \(V_i'\), hence outside \(T_i\), 
so $e$ can be added to \(M_i\), 
and the result is a matching in \(G''[V_i]\) larger than \(M_i\). 
This contradicts the maximality of \(M_i\). 
Hence, \(V_i'\) is independent in \(G''\).

Since $V_i'=V_i\setminus T_i$, 
deleting the \(|T_i|\) vertices of \(T_i\) from \(V_i\) 
enlarges the symmetric difference with \(C_i\) by at most \(|T_i|\). 
In light of (\ref{eq25}) and the bound \(|T_i|\le 2(q-1)\), we obtain
\begin{equation}
|V_{i}^{'}\setminus C_i|+|C_i\setminus V_{i}^{'}|
\le |V_{i}\setminus C_i|+|C_i\setminus V_{i}|+|T_i| = o(t).
\notag
\end{equation}
Together with (\ref{eq4}), this yields
$
 |V_{i}^{'}|=(1+o(1))t.
$

(ii) Fix distinct \(i,j\in[r]\) and a vertex \(v_{0}\in V_i'\). 
Since \(v_{0}\in V_i'\subseteq V_i\), (\ref{eq24}) and part (i) of Claim~\ref{claim3.6} give
$
|N_{V_j'}(v_{0})|
\ge |N_{C_{j}}(v_{0})|\!-\!|C_j\setminus V_j'|
\ge (1\!-\!2\eps\!-\!o(1))t.
$
Next, consider a missing edge $uv$ between \(V_i'\) and \(V_j'\) in \(G''\),
with \(u\in V_i'\), \(v\in V_j'\) and \(i<j\). 
If $u\in C_i$ and $v\in C_j$, then $uv\in E(T_t)\setminus E(G'')$. 
Otherwise, at least one endpoint of $uv$ lies in $\bigcup_{\ell=1}^{r}(V_\ell'\setminus C_\ell)$.
Hence, (\ref{eq101}) and part (i) of Claim~\ref{claim3.6} show that the number of missing cross edges 
between distinct parts of \(G''-S\) satisfies
\begin{equation}
\sum_{1\le i<j\le r}
\!\!\big(|V_i'||V_j'|\!-\!e_{G''}(V_i',V_j')\big)
\le d(G'',T_t)
+\big(\sum_{\ell=1}^r|V_\ell'\setminus C_\ell|\big)
 \big(\sum_{j=1}^r|V_j'|\big)
=o\big(t^2\big).
\notag
\end{equation}

(iii) Since $S=S''\cup\big(\bigcup_{i=1}^r T_i\big)$,
the bound on \(|S''|\) in Claim~\ref{claim3.4}, together with \(|T_i|\le 2(q-1)\) from Claim~\ref{claim3.5},
gives $|S|\le |S''|+2r(q-1)=O_{H,\varepsilon}(1)$.
\end{proof}

For every $y\in S$ and $i \in [r]$,
let
$
p_{iy}:=|N_{V_{i}^{'}}(y)|\big/|V_{i}^{'}|.
$
\begin{claim}\label{claim3.7}
$
\sum_{y\in S} \prod_{i=1}^{r}p_{iy} \le q-1+o(1).
$
\end{claim}

\begin{proof}
We first show that
$
\min_{i\in[r]}
|V_{i}^{'}\cap\bigcap_{y\in Q'}N(y)|=o(t)
$
uniformly over all $q$-element subsets \(Q'\) of $S$.
Suppose to the contrary that there exists \(\delta>0\) such that, 
for infinitely many $t$, 
some $q$-element subset \(Q'\subseteq S\) has at least \(\delta t\) common neighbors in every \(V_{i}'\).
For each such $t$, fix one such \(Q'\) and choose $h$ of its common neighbors from each part. 
For all sufficiently large $t$, the number of choices is at least
$\binom{\lfloor\delta t\rfloor}{h}^{\,r}\ge c\,t^{rh}$,
where $c>0$ depends only on \(\delta\), $h$ and $r$.

Next, fix two vertices $u$ and $v$ in distinct parts such that $uv\notin E(G'')$.
We may assume without loss of generality that \(u\in V_{1}'\) and \(v\in V_{2}'\).
If both $u$ and $v$ are chosen, then we must choose $h-1$ additional
vertices from each of $V_{1}'$ and $V_{2}'$ and $h$ vertices from each of
the remaining $r-2$ parts.
Altogether, \(2(h-1)+(r-2)h=rh-2\) further vertices are to be chosen. 
It follows from part (i) of Claim~\ref{claim3.6} that
\(|V_{i}^{'}|=O(t)\) for every $i\in[r]$.
Thus, the number of choices containing both $u$ and $v$ is $O(t^{rh-2})$.
Moreover, part (ii) of Claim~\ref{claim3.6} implies that 
the total number of missing edges between distinct parts is \(o(t^{2})\). 
Summing the bound $O(t^{rh-2})$ over all such missing edges gives $o(t^2)\cdot O(t^{rh-2})=o(t^{rh})$
as an upper bound on the number of choices that contain both endpoints of at least one missing edge.
Since $ct^{rh}-o(t^{rh})>0$ for all sufficiently large $t$,
there is a choice of $h$ common neighbors of \(Q'\) in each \(V_{i}'\) 
such that any two chosen vertices from distinct parts are adjacent. 
Each chosen vertex is adjacent to every vertex of \(Q'\), 
so the $r$ chosen sets together with \(Q'\) are the parts of a copy of $K_{q,h,\ldots,h}$ in $G''$.

In the fixed $(r+1)$-coloring of $H$, the edges between the first two color
classes form a matching of size $q$.
Since the unmatched vertices in the first color class have no neighbors in the second class, 
we may move them all to the second class.
This gives a proper \((r+1)\)-coloring of $H$ in which the first color class has exactly $q$ vertices, 
while each of the remaining $r$ classes has at most $h$ vertices. 
Hence, $H$ embeds in \(K_{q,h,\ldots,h}\), and \(K_{q,h,\ldots,h}\) embeds in \(G''\).
Thus, \(G''\) contains a copy of $H$, a contradiction.
Consequently, every $q$-element subset \(Q'\subseteq S\) has only \(o(t)\) common neighbors 
in at least one of the parts \(V_1',\ldots,V_r'\), uniformly over all such \(Q'\).

Consider all $r$-tuples \((a_1,\dots,a_r)\) with \(a_i\in V_i'\) for each \(i\in[r]\).
Fix a $q$-element subset \(Q'\subseteq S\) and 
count those tuples in which every \(a_i\) is adjacent to all vertices of \(Q'\).
In view of the preceding estimate, 
there is an index \(i\in[r]\) for which \(a_i\) has only \(o(t)\) choices.
For each \(j\ne i\), the number of choices for \(a_j\) 
is at most $|V_{j}'|=O(t)$ in view of part (i) of Claim \ref{claim3.6}.
Hence, the number of tuples satisfying this requirement is 
\(o(t^{r})\), uniformly over all such \(Q'\).

According to part (iii) of Claim~\ref{claim3.6}, $|S|=O(1)$, 
hence there are only $\binom{|S|}{q}=O(1)$ possible choices for $Q'$. 
Every tuple with at least $q$ common neighbors in $S$
is counted for at least one choice of $Q'$. 
Summing over the \(O(1)\) such choices, 
we deduce that the number of tuples 
\((a_{1},\dots,a_{r})\in V'_{1}\times\cdots\times V'_{r}\) 
with at least $q$ common neighbors in $S$ is \(o(t^{r})\). 
Each of these $o(t^{r})$ tuples has at most \(|S|\) common neighbors in $S$, 
whereas any other tuple has at most \(q-1\).

Finally, we count the ordered tuples $(y,a_1,\ldots,a_r)$ with
$y\in S$, $a_i\in V_{i}'$ and $ya_i\in E(G'')$ for every $i\in[r]$. 
For a fixed $y\in S$, there are $\prod_{i=1}^r |N_{V_{i}^{'}}(y)|$ such tuples.
Double counting therefore gives
$
\sum_{y\in S}\prod_{i=1}^r|N_{V_{i}^{'}}(y)|
\le (q-1)\prod_{i=1}^r|V_{i}^{'}|+|S|\,o(t^r).
$
Dividing both sides by $\prod_{i=1}^r |V_{i}^{'}|$ 
and using parts (i) and (iii) of Claim \ref{claim3.6}, 
we obtain the claimed inequality.
\end{proof}

Let $W=\{w\in S:\prod_{j=1}^{r}p_{jw}>\frac{1}{2}\}$.
\begin{claim}\label{claim3.8}
For all sufficiently large $t$, the following statements hold.

(i) $|W|=q-1$ and $\prod_{j=1}^r p_{jw}=1-o(1)$ for every $w \in W.$

(ii) There exist independent sets \(V_{1}'',\ldots,V_{r}''\) of \(G''\) with \(V_{i}''\supseteq V_{i}'\) for each \(i\in[r]\), such that
\(V(G'')=W\cup V_{1}''\cup\cdots\cup V_{r}''\)
is a disjoint union.
\end{claim}

\begin{proof}
(i) For each $y\in S$,
let $
\sigma_y:=\sum_{j=1}^{r}p_{jy}$ and $\pi_y:=\prod_{j=1}^{r}p_{jy}.$
In view of parts (i) and (iii) of Claim \ref{claim3.6} and the definition of $p_{jy}$, we have
\begin{equation}\label{eq122}
d(y)
=\sum_{j=1}^{r}|N_{V_j'}(y)|+|N_{S}(y)|
=\sum_{j=1}^{r}p_{jy}|V_j'|+O(1)
=t\sigma_y+o(t)
\end{equation}
for every $y\in S.$
Combining (\ref{eq110}) with (\ref{eq122}), we get
$
x_y=
(\frac1{r-1}\sigma_y+o(1))\big/\sqrt{rt}.
$
Set
$\mu=\sum_{y\in S}x_y^2$.
Part (iii) of Claim~\ref{claim3.6} gives \(|S|=O(1)\).
Squaring the expression for \(x_{y}\) and summing over \(y\in S\) yields
\[
\mu=\frac{1}{r(r-1)^{2}t}\sum_{y\in S}\sigma_{y}^{2}+o(t^{-1})=O(t^{-1}).
\]
Using (\ref{eq102}) and \((1-\mu)^{-1}=1+O(t^{-1})\), we obtain
$\rho(G'')\mu/(1\!-\!\mu)
=\frac1{r(r-1)}
\sum_{y\in S}
\sigma_y^2
+o(1).
$

Since $\|\boldsymbol x\|_2=1$, we have
$$\sum_{v\in V(G'')\setminus S}\!\!x_v^2
=\sum_{v\in V(G'')}\!\!x_v^2-\sum_{y\in S}x_y^2
=1-\mu.$$
The Rayleigh principle and the eigenvalue equation give
\begin{align*}
\rho(G''-S)(1-\mu)
&\ge \!\!\!\!\sum_{uv\in E(G''-S)}\!\!\!\!2x_ux_v
=\rho(G'')-2\sum_{y\in S}x_y
\sum_{v\in N(y)}x_v
+\!\!\!\!\sum_{uv\in E(G''[S])}\!\!\!\!2x_ux_v\\
&=\rho(G'')(1\!-\!2\mu)
+\!\!\!\!\sum_{uv\in E(G''[S])}\!\!\!\!2x_ux_v
\ge\rho(G'')(1\!-\!2\mu).
\notag
\end{align*}
Consequently,
$
\rho(G'')
\le \rho(G''\!-\!S)
+\rho(G'')\mu/(1\!-\!\mu).
$
Part (i) of Claim~\ref{claim3.6} implies that
\(V_i'\) is independent for every \(i\in[r]\).
Hence, \(G''-S\) is $r$-partite.
It follows from Lemma~\ref{lem-2.3} that
$
\rho(G''\!-\!S)
\le \sqrt{\theta_re(G''\!-\!S)}.
$
Combining this bound with the asymptotic formula for \(\rho(G'')\mu/(1-\mu)\) yields
\begin{equation}\label{eq210}
\rho(G'')
\le
\sqrt{\theta_re(G''\!-\!S)}
+\frac1{r(r\!-\!1)}
\sum_{y\in S}
\sigma_y^2
+o(1).
\end{equation}

On the other hand, part (iii) of Claim \ref{claim3.6} gives $e(G''[S])=O(1)$.
With (\ref{eq122}), this yields
\begin{equation}\label{eq136}
e(G''\!-\!S)
=e(G'')-\sum_{y\in S}d(y)+e(G''[S])
=e(G'')-t\sum_{y\in S}\sigma_y+o(t)
=\binom{r}{2}t^2+o(t^2),
\end{equation}
where the last equality follows from (\ref{eq102*}) and
$
0\leq\sum_{y\in S}\sigma_y\leq r|S|=O(1).
$
Rationalizing the difference of the two square roots 
and using (\ref{eq102*}) and (\ref{eq136}), we deduce
\begin{align*}
\sqrt{\theta_re(G'')}
-\sqrt{\theta_re(G''\!-\!S)}
=
\frac{\theta_r\sum_{y\in S}\sigma_y+o(1)}{2(r\!-\!1)+o(1)}
=\frac1r\sum_{y\in S}\sigma_y+o(1).
\notag
\end{align*}
Combining the equality above with (\ref{eq210}), we have
\begin{equation}\label{eq120}
\begin{aligned}
\rho(G'')-\sqrt{\theta_re(G'')}
\le\frac1{r(r\!-\!1)}
\sum_{y\in S}
\sigma_y
(\sigma_y-r+1)
+o(1).
\end{aligned}
\end{equation}

Note that $0\le p_{jy}\le 1$ for every $j\in[r]$.   Hence,
$1-\pi_y
\le\sum_{j=1}^{r}(1-p_{jy})
=r-\sigma_y,$
that is, $
\sigma_y-r+1
\le\pi_y
$. Multiplying this bound by $\sigma_y$ and using
$1-\pi_y\le r-\sigma_y$ gives
$$
r\pi_y
-\sigma_y
(\sigma_y-r+1)
\ge
(r-\sigma_y)
\pi_y
\ge
(1-\pi_y)
\pi_y
\ge0.
$$
Since $e(G'')\le m$, it follows from (\ref{eq100}) and (\ref{eq120}) that
$r(q-1)
\le
\sum_{y\in S}
\sigma_y
(\sigma_y-r+1)
+o(1).$
Combining this lower bound with Claim~\ref{claim3.7} and using \(\sigma_{y}(\sigma_{y}-r+1)\le r\pi_{y}\) for every \(y\in S\), we get
\begin{equation}\label{eq121}
0\leq
\sum_{y\in S}
\big(
r\pi_y
-\sigma_y
(\sigma_y-r+1)
\big)
\le
r\big(\sum_{y\in S}\pi_y
-q+1\big)+o(1)
\le o(1).
\end{equation}
Together with Claim~\ref{claim3.7}, (\ref{eq121}) gives
\begin{equation}\label{eq37}
\sum_{y\in S}\pi_y=q-1+o(1).
\end{equation}
Furthermore, (\ref{eq121}) combined with the bound $r\pi_y-\sigma_y(\sigma_y-r+1)\ge
(1-\pi_y)
\pi_y$ yields
$
\sum_{y\in S}(1-\pi_y)\pi_y=o(1).
$
The definition of $W$ gives $\pi_w>1/2$ for every $w\in W$.
Thus,
$
0\le 1-\pi_w\le 2(1-\pi_w)\pi_w=o(1).
$
Hence,
$
\pi_w=1-o(1)
$
for every $w\in W$.

For every $y\in S\setminus W$, the definition of $W$ implies $\pi_y\le1/2$.
Since \(\sum_{y\in S}(1-\pi_y)\pi_y=o(1)\) and all summands are nonnegative, 
\((1-\pi_y)\pi_y=o(1)\) uniformly for \(y\in S\).
For \(y\in S\setminus W\), we then have 
$
0\le\pi_y\le2(1-\pi_y)\pi_y=o(1).
$
The inclusion \(W\subseteq S\) and part (iii) of Claim~\ref{claim3.6} give \(|W|\le|S|=O(1)\).
Combining this with (\ref{eq37}) and the estimate \(\sum_{y\in S\setminus W}\pi_y=o(1)\), we obtain
\begin{equation}
q-1+o(1)
=\sum_{y\in S}\pi_y
=\sum_{w\in W}\pi_w+\sum_{y\in S\setminus W}\pi_y
=|W|+o(1).
\notag
\end{equation}
Since both \(|W|\) and \(q-1\) are integers, we conclude that \(|W|=q-1\) for all sufficiently large $t$.

(ii) Each summand in the first sum in (\ref{eq121}) is nonnegative.
Thus,
$r\pi_y-\sigma_y(\sigma_y-r+1)=o(1)$
uniformly for all $y\in S$.
Since \(\pi_y=o(1)\) uniformly for \(y\in S\setminus W\), it follows that
$\sigma_y(\sigma_y-r+1)=o(1)$
uniformly for all such $y$.
Combining (\ref{eq103}) and (\ref{eq122}) gives
$\sigma_y=d(y)/t+o(1)
\ge r-1-\varepsilon-o(1)
$
for every $y\in S$.
In view of \(\sigma_y\ge r-1-\varepsilon-o(1)\ge1\) for all sufficiently large $t$, 
the estimate \(\sigma_y(\sigma_y-r+1)=o(1)\) forces $\sigma_y=r-1+o(1)$ for every $y \in S\setminus W$.
For each \(y\in S\setminus W\), choose \(i=i(y)\in[r]\) such that
$p_{iy}=\min_{j\in[r]}p_{jy}$.
The choice of $i$ gives 
$
0\le p_{iy}^{r}\le\prod_{j=1}^{r}p_{jy}
=\pi_y=o(1),
$
and hence $p_{iy}=o(1)$.
Recall that $\sigma_y=r-1+o(1)$.
It follows that
$
\sum_{j\ne i}(1-p_{jy})
=r-1-\sigma_y+p_{iy}=o(1).$
As all summands are nonnegative, we conclude that
\begin{equation}\label{eq130}
p_{jy}=1-o(1) 
\end{equation}
for every $y\in S\setminus W$ and $j\in[r]\setminus\{i(y)\}.$
Thus, for every \(y\in S\setminus W\) and all sufficiently large $t$, 
there is exactly one index \(i\in[r]\) with \(p_{iy}<1/2\), namely \(i=i(y)\).
For $i\in[r]$, let
$V_i'':=V_i'\cup
\{y\in S\setminus W:p_{iy}<\frac12\}$.
Each vertex of $S\setminus W$ is added to exactly one of the sets $V_1',\ldots,V_r'$.
Claim~\ref{claim3.6} then ensures that $V(G'')=W\cup V_1''\cup\cdots\cup V_r''$ is a disjoint union.

We now show that $V_i''$ is independent for every $i\in[r]$.
Suppose to the contrary that $G''[V_i'']$ contains an edge $uv$
for some $i\in[r]$.
Part (i) of Claim~\ref{claim3.8} gives
$
\pi_w=1-o(1)
$
for every $w\in W$.
Since $0\le p_{jw}\le1$, we have
$
1-o(1)=\pi_w\le p_{jw}\le1,
$
so that
\begin{equation}\label{eq131}
p_{jw}=1-o(1) 
\end{equation}
for every $w\in W$ and every $j\in[r].$

The estimate \eqref{eq131} and part (i) of Claim \ref{claim3.6} give $
|N_{V_i'}(w)|
=p_{iw}|V_i'|=(1+o(1))t
$ for every \(w\in W\). 
Since \(|W|=q-1\) while each of these sets has size \((1+o(1))t\), 
we may greedily choose pairwise distinct vertices 
\(z_{w}\in N_{V'_{i}}(w)\setminus\{u,v\}\) for \(w\in W\).
In view of $W\cap V_i''=\varnothing$ and $V_i'\subseteq V_i''$, the $q$ edges of \(M:=\{uv\}\cup\{wz_{w}:w\in W\}\) are pairwise disjoint, so $M$ is a matching of size $q$ in \(G''\).

Let $U:=V(M)$ be the set of endpoints of the edges of $M$. Then $|U|=2q$.
For each $j\neq i$, set
$D_j:=V_j'\cap\big(\bigcap_{b\in U}N(b)\big),$
and let $D_i:=V_i'\setminus U$. 
Fix an arbitrary $j\neq i$. 
According to part (ii) of Claim \ref{claim3.6}, we derive
$|N_{V_j'}(b)|\ge(1\!-\!2\varepsilon\!-\!o(1))t$ 
for every $b\in U\cap V_i'$.
Since $u,v\in V_i''$ and $z_w\in V_i'$ for every $w\in W$, 
we have $U\setminus V_i'\subseteq W\cup(V_i''\setminus V_i').$
It follows from (\ref{eq130}), (\ref{eq131}) and part (i) of Claim~\ref{claim3.6} that
$|N_{V_j'}(b)|=p_{jb}|V_j'|=(1+o(1))t$ for every $b\in U\setminus V_i'$.
Combining the two cases, for every \(b\in U\) and every \(j\neq i\),
$$\big|V_j'\setminus N(b)\big|
=\big|V_j'\big|\!-\!\big|N_{V_j'}(b)\big|
\le\big(2\varepsilon+o(1)\big)t.$$
Recalling that \(|U|=2q\), we deduce from part (i) of Claim~\ref{claim3.6} and the preceding estimate that
$$\big|D_j\big|
\ge \big|V_j'\big|-\sum_{b\in U}\big|V_j'\setminus N(b)\big|
\ge\big(1\!-\!4q\varepsilon\!-\!o(1)\big)t$$
for every $j\neq i$.
With $|U|=2q=O(1)$, part (i) of Claim \ref{claim3.6} gives $|D_i|=|V_i'\setminus U|=(1+o(1))t$.
Finally, \(\varepsilon<1/(8q)\) makes the bound \(|D_{j}|\ge(1-4q\varepsilon-o(1))t\) positive and of order $t$, while \(D_{j}\subseteq V'_{j}\) gives \(|D_{j}|\le|V'_{j}|=(1+o(1))t\), hence \(|D_{j}|=\Theta(t)\) for every \(j\in[r]\).

In view of part (ii) of Claim \ref{claim3.6}, the total number of missing cross edges is $o(t^2)$. 
For each \(j\in[r]\), 
the number of ways to choose a set \(W_{j}\subseteq D_{j}\) of size $h$ is \(\Theta(t^{h})\).
Thus, the number of choices for \((W_{1},\dots,W_{r})\) is \(\Theta(t^{rh})\).
Consequently, for any fixed missing cross edge, only \(O(t^{rh-2})\) of these choices contain it, and by the union bound the number of choices containing at least one missing cross edge is
$o(t^2)\cdot O(t^{rh-2})=o(t^{rh})$.
Hence, for sufficiently large $t$,
we can choose sets $W_j\subseteq D_j$ with $|W_j|=h$ for every $j\in[r]$ such that all edges between \(W_{j}\) and \(W_{\ell}\) are present for any two distinct \(j,\ell\in[r]\).

The construction gives
$U\cap\bigcup_{j=1}^{r}W_j=\varnothing,$
and every vertex of $U$ is adjacent to every vertex of $\bigcup_{j\neq i}W_j$.
Recall that in the fixed $(r+1)$-coloring of $H$, 
the subgraph induced by the first two color classes consists of a matching of size $q$ 
together with possibly some isolated vertices.
Map these $q$ independent edges bijectively onto the edges of the matching $M$, 
and send the remaining vertices of the first two color classes into $W_i$.
Finally, assign each of the remaining $r-1$ color classes to a distinct $W_j$ with $j\neq i$.
The construction makes this map injective and adjacency-preserving, 
so $H\subseteq G''$, contradicting the fact that $G''$ is $H$-free.
Therefore, $V_i''$ is independent for every $i\in[r]$.
\end{proof}

\begin{proof}[{\bf Proof of Theorem \ref{thm5}}]
It follows from part (ii) of Claim~\ref{claim3.8} that the graph $F:=G''-W$ is $r$-partite.
Note that $q\ge 2$ and $e(F)\le e(G'')$. 
Lemma~\ref{lem-2.3} and \eqref{eq100} therefore yield 
$\rho(G'')\!>\!\sqrt{\theta_re(F)}\ge\rho(F).$
We adopt the notation of Lemma~\ref{lem-2.8} with $G$ replaced by $G''$, 
rescaling the eigenvector so that $\|\boldsymbol{y}\|_2=1$.
Since $\boldsymbol \alpha=B^{\mathsf T}\boldsymbol y$ and $\|\boldsymbol y\|_2=1$, 
the Cauchy--Schwarz inequality and Claim \ref{claim3.8} give
\begin{equation}
\alpha_u^2=\big(\!\!\sum_{z\in N_{W}(u)}\!\!y_z\big)^2
\le \big|N_{W}(u)\big|\sum_{z\in N_{W}(u)}\!\!y_z^2
\le \big|N_{W}(u)\big|\le q-1
\notag
\end{equation}
for every $u\in V(F)$.
Summing the above inequality over $u\in V(F)$ gives
$
\|\boldsymbol \alpha\|_2^2
\le\sum_{u\in V(F)}|N_{W}(u)|
=e_{G''}(W,V(F))$.
Moreover, $2\alpha_u\alpha_z\leq \alpha_u^2+\alpha_z^2\leq2(q\!-\!1)$ for every edge $uz\in E(F)$. It follows that
$
\boldsymbol \alpha^{\mathsf T}A(F)\boldsymbol \alpha
=2\sum_{uz\in E(F)}\alpha_u\alpha_z
\le2(q\!-\!1)e(F)$.

Let $n=|V(F)|$, and let $\lambda_1,\dots,\lambda_n$ be the eigenvalues of $A(F)$.
Since $A(F)$ is real symmetric, 
the spectral theorem provides an orthonormal basis of eigenvectors $\boldsymbol u_1,\ldots,\boldsymbol u_n$, 
where $\boldsymbol u_i$ corresponds to the eigenvalue $\lambda_i$.
For each $i\in [n]$, define $c_i=\boldsymbol u_i^{\mathsf T}\boldsymbol \alpha$. Then
$\sum_{i=1}^n c_i^2=\|\boldsymbol \alpha\|_2^2$ and
$\sum_{i=1}^n \lambda_i c_i^2=\boldsymbol \alpha^{\mathsf T}A(F)\boldsymbol \alpha$.
For each $i\in[n]$, the bound
$|\lambda_{i}|\le\rho(F)
\le\sqrt{\theta_re(F)}<\rho(G'')$
gives
\begin{equation}
\frac1{\rho(G'')\!-\!\lambda_{i}}
=\frac{\rho(G'')+\lambda_{i}}{\rho^{2}(G'')\!-\!\lambda_{i}^2}
\le\frac{\rho(G'')+\lambda_{i}}
{\rho^{2}(G'')\!-\!\theta_re(F)}
\le\frac1{\rho(G'')\!-\!\sqrt{\theta_re(F)}}.
\notag
\end{equation}
It follows from the inequality above, Lemma \ref{lem-2.8}, the extremal property of the Rayleigh quotient and the spectral theorem that
\begin{equation}
\rho(G'')\!-\!\rho(G''[W])\le\sum_{\ell=0}^{\infty}\frac{\boldsymbol \alpha^{\mathsf T}A(F)^{\ell}\boldsymbol \alpha}{\rho(G'')^{\ell+1}}
\le\frac{\rho(G'')\|\boldsymbol \alpha\|_2^{2}+\boldsymbol \alpha^{\mathsf T}A(F)\boldsymbol \alpha}{\rho^{2}(G'')\!-\!\theta_re(F)}
\le\frac{\|\boldsymbol \alpha\|_2^{2}}{\rho(G'')\!-\!\sqrt{\theta_re(F)}}.
\notag
\end{equation}
Combining the above inequalities with
$\|\boldsymbol \alpha\|_2^2\le e_{G''}(W,V(F))$
and
$\boldsymbol \alpha^{\mathsf T}A(F)\boldsymbol \alpha\le 2(q\!-\!1)e(F)$ gives
\begin{equation}\label{eq135}
\rho(G'')\!-\!\rho(G''[W])\le\min\Big\{\frac{e_{G''}(W,V(F))}{\rho(G'')\!-\!\sqrt{\theta_re(F)}}, 
\frac{\rho(G'')e_{G''}(W,V(F))\!+\!2(q\!-\!1)e(F)}{\rho^{2}(G'')\!-\theta_re(F)}\Big\}.
\end{equation}

For each $v\in W$, the row of $A(G''[W])^{2}+A(G''[W])$ indexed by $v$ has sum
\begin{equation}
d_{G''[W]}(v)+\sum_{w\in N_{G''[W]}(v)}\!\!d_{G''[W]}(w)
\le\sum_{w\in W}d_{G''[W]}(w)=2e(G''[W]).
\notag
\end{equation}
Since $\rho^{2}(G''[W])+\rho(G''[W])$ is an eigenvalue of the nonnegative matrix $A(G''[W])^{2}+A(G''[W])$,
the maximum row sum bound gives
$\rho^{2}(G''[W])+\rho(G''[W])\le 2e(G''[W]).$
Combining this with $\rho(G''[W])\le |W|-1=q-2$ yields
\begin{equation}\label{eq140}
0\le\binom{q\!-\!1}{2}\!-\!e(G''[W])
\le\frac{q\!-\!1\!+\!\rho(G''[W])}{2}\big(q\!-\!2\!-\!\rho(G''[W])\big)
\le(q\!-\!1)\big(q\!-\!2\!-\!\rho(G''[W])\big).
\end{equation}

In view of 
$e(G''-S)\le e(F)\le e(G'')$,
(\ref{eq102*}) and (\ref{eq136}) imply
$e(F)=\binom{r}{2}t^{2}+o(t^{2}).$
Let $u>0$ be such that
$e(F)=\binom{r}{2}u^{2}.$
Then $u=(1+o(1))t$.
For any real number $x>0$, define
\begin{equation}
\Psi(x)=\big(\rho(G'')\!-\!\rho(G''[W])\big)\big(\rho(G'')\!-\!(r\!-\!1)x\big)-r(q-\!\!1)x.
\notag
\end{equation}
Since
$\sqrt{\theta_re(F)}=(r-1)u$ and $2(q\!-\!1)e(F)=(r\!-\!1)u\cdot r(q\!-\!1)u$,
\eqref{eq135} and the definition of $\Psi$ give
\begin{equation}\label{eq137}
e_{G''}\big(W,V(F)\big)-r(q-1)u
\ge\max\big\{\Psi(u), \big(1+(r\!-\!1)u\big/\rho(G'')\big)\Psi(u)\big\}.
\end{equation}

Set
$$c=\frac{\binom{r}{2}(t+u)+r(q-1)}
{(r-1)\bigl(\rho(G'')-\rho(G''[W])\bigr)+r(q-1)}.$$
It follows from part (i) of Claim \ref{claim3.8} that $\rho(G''[W])\le q-2=O(1)$.
Recall that $u=(1\!+\!o(1))t$.
In view of \eqref{eq102},
$c=r/(r\!-\!1)+o(1)
$ and $
1+(r\!-\!1)u\big/\rho(G'')=2+o(1).$
Also, since $r\ge3$, $1<r/(r-1)<2$.
These three estimates together yield
$1<c<1\!+\!(r\!-\!1)u\big/\rho(G'')$ for all sufficiently large $t$.
Combining this with \eqref{eq137} gives
$e_{G''}(W,V(F))-r(q-1)u\ge c \Psi(u),$
with equality only if $\Psi(u)=0$.
On the other hand, the definitions of $c$ and $\Psi$ imply
\begin{equation}\label{eq141*}
c\big(\Psi(t)-\Psi(u)\big)
=\Big(\binom{r}{2}(t\!+\!u)+r(q\!-\!1)\Big)(u\!-\!t)
=\binom{r}{2}(u^{2}\!-\!t^{2})+r(q\!-\!1)(u\!-\!t).
\end{equation}
Recall that $e(F)=\binom{r}{2}u^{2}$. 
Adding \eqref{eq141*} to the preceding inequality and applying \eqref{eq140}, we obtain
\begin{equation}\label{eq141}
c\Psi(t)
\le e(G'')\!-\!m_t\!+\!\binom{q\!-\!1}{2}\!-\!e(G''[W])
\le e(G'')\!-\!m_t\!+\!(q\!-\!1)\bigl(q\!-\!2\!-\!\rho(G''[W])\bigr).
\end{equation}

In light of \eqref{eq102*} and the equality $m=\binom{r}{2}t^{2}+O(t)$,
we have
\[
1-\sqrt{e(G'')/m}
=\frac{m-e(G'')}{m+\sqrt{m\,e(G'')}}
=\frac{1+o(1)}{r(r-1)t^2}\bigl(m\!-\!e(G'')\bigr).
\]
For all sufficiently large $t$, \eqref{eq99*}, \eqref{eq201} and this equality yield
\begin{equation}\label{eq142}
rt\bigl(\rho(G_{q,r,t})-\rho(G'')\bigr)
\le\bigl(1-\eta\big/\sqrt{\theta_r}+o(1)\bigr)\bigl(m\!-\!e(G'')\bigr).
\end{equation}

Let $\gamma_t:=\rho(G_{q,r,t})-(r-1)t.$ 
From \eqref{eq200} and the definition of $\Psi$, we know that
\begin{equation}
\Psi(t) =\big(\rho(G'')\!-\!\rho(G_{q,r,t})\big)\big(\rho(G'')\!+\!\gamma_{t}\!-\!\rho(G''[W])\big)+\gamma_{t}\bigl(q\!-\!2\!-\!\rho(G''[W])\bigr).
\notag
\end{equation}
Given \eqref{eq99*} and $c>1$, we deduce \(c\gamma_{t}-(q-1)>0\) for sufficiently large $t$.
Moreover, the preceding estimates imply
$c\bigl(\rho(G'')+\gamma_{t}-\rho(G''[W])\bigr)=(1+o(1))rt.$
Substituting the expression for $\Psi(t)$ into \eqref{eq141} and using this estimate together with \eqref{eq142}, we arrive at
\begin{equation}
0\ge m_t-m
+\big(\eta\big/\sqrt{\theta_r}+o(1)\big)\big(m\!-\!e(G'')\big)
+\big(c\gamma_{t}\!-\!q\!+\!1\big)\big(q\!-\!2\!-\!\rho(G''[W])\big).
\notag
\end{equation}
All three terms on the right-hand side are nonnegative for sufficiently large \(t\), since $e(G'')\le m\le m_t$, $\rho(G''[W])\le q-2$, \(c\gamma_t>q-1\) and $\eta>0$ is fixed. 
Hence,
$m=e(G'')=m_t$ and $\rho(G''[W])=q-2.$
Substituting \(\rho(G''[W])=q-2\) into \eqref{eq140} gives $e(G''[W])=\binom{q-1}{2}$, 
and part (i) of Claim~\ref{claim3.8} then yields \(G''[W]\cong K_{q-1}\).

Since $G''\subseteq G$ and $e(G'')=e(G)=m$, we have $E(G'')=E(G)$, so
$\rho(G'')=\rho(G)\ge\rho(G_{q,r,t})$.
With $\rho(G''[W])=q-2$, the definition of $\Psi$ gives
$$\Psi(t)=\big(\rho(G'')-\rho(G_{q,r,t})\big)\big(\rho(G'')-\rho(G''[W])+\gamma_t\big)\ge0,$$
where the second factor is strictly positive.
On the other hand, since $e(G'')=m_t$, 
equation \eqref{eq141} yields $c\Psi(t)\le 0.$
Therefore, $\Psi(t)=0$ and $\rho(G'')=\rho(G_{q,r,t})$, 
and all inequalities in \eqref{eq141} hold with equality.
Equality in the first inequality of \eqref{eq141}, together with \eqref{eq141*} and
$e(F)=\binom{r}{2}u^2$, gives $e_{G''}(W,V(F))-r(q-1)u=c\Psi(u)$. 
In view of \eqref{eq137} and the bound $1<c<1+(r-1)u/\rho(G'')$, 
this equality forces $\Psi(u)=0$. 
As $\Psi$ is strictly decreasing, $\Psi(u)=\Psi(t)=0$ gives $u=t$.
Consequently,
$e(F)=\binom r2t^2$ and 
$e_{G''}(W,V(F))=r(q\!-\!1)t$.

The identities $e(F)=\binom{r}{2}t^{2}$ and $e_{G''}(W,V(F))=r(q-1)t$, 
together with $\Psi(t)=0$, imply that both upper bounds in \eqref{eq135} hold with equality.
In particular, equality in the second bound forces
$\boldsymbol \alpha^{\mathsf T}A(F)\boldsymbol \alpha=2\sum_{vw\in E(F)}\alpha_{v}\alpha_{w}
=2(q\!-\!1)e(F)$.
Since $0\le \alpha_v\le\sqrt{q-1}$ for every $v\in V(F)$, 
each product $\alpha_{v}\alpha_{w}$ in the sum is at most $q-1$.  
Hence, both endpoints of every edge $vw$ of $F$ satisfy $\alpha_v^{2}=\alpha_w^{2}=q-1$.
On the other hand, combining (\ref{eq103}) and Claim \ref{claim3.8} yields
$$|N_F(v)|\ge |N(v)|\!-\!(q\!-\!1)>(r\!-\!1\!-\!\varepsilon)t\!-\!(q\!-\!1)>0$$
for every $v\in V(F)$.
Hence, $F$ has no isolated vertices, so that
$q-1=\alpha_v^{2}\le |N_{W}(v)|\le q-1$ for every $v\in V(F)$,
and all edges between $W$ and $V(F)$ are present.
Counting these edges gives
$|V(F)|=e_{G''}(W,V(F))/(q-1)=rt.$
As $F$ is $r$-partite on $rt$ vertices with
$e(F)=\binom{r}{2}t^{2}=e(T_r(rt)),$
the equality case of Tur\'{a}n's theorem gives $F\cong T_r(rt)$.
Therefore,
$G''\cong K_{q-1}\vee T_r(rt)=G_{q,r,t}.$
Finally, $G''\subseteq G$ and $e(G'')=e(G)$ imply $E(G'')=E(G)$. 
As $G$ has no isolated vertices, $G=G''$.
Consequently, $m=m_t$ and $G\cong G_{q,r,t}$.
\end{proof}

\end{document}